%% file: Mixed_prec_stat_iter_report.tex
\documentclass[a4paper,fleqn]{siamltex}

\usepackage{graphicx} 
\usepackage{amsmath} 
\usepackage{algorithm}
\usepackage{algpseudocode}
\usepackage{float}
\usepackage[position=bottom]{subcaption}

\newcommand{\ichi}[1]{}
\newcommand{\IndState}{\State\quad}
\newcommand{\DIndState}{\State\quad\quad}

\begin{document}
\let\WriteBookmarks\relax
\def\floatpagepagefraction{1}
\def\textpagefraction{.001}
\markboth{Mixed-precision Stationary Iterations}{I. Yamazaki and D. B. Szyld}

\title{Mixed-precision Stationary Iterations\thanks{This version 30 November 2026}}
   
\author{Ichitaro Yamazaki\thanks{Sandia National Laboratories,
                {Albuquerque},
                {New Mexico}, 
                {U.S.A},
email: iyamaza@sandia.gov,
orcid: 0009-0003-7248-573X}
\and 
Daniel B. Szyld\thanks{Temple University,
                {Philadelphia},
                {Pennsylvania}, 
                {U.S.A},
email:
szyld@temple.edu,
orcid: 00000-0001-8010-0391}
}

\maketitle

\begin{abstract}
We study the use of mixed-precision to improve the performance of stationary iterations by reducing the amount of data movement required by the iterations. We focus, in particular, on the mixed precision iterative refinement (IR), where the lower-precision stationary iteration is used to compute the correction to the current approximate solution. We show that under some assumptions, the relative residual norm using the mixed-precision IR converges at the same linear rate as the uniform double precision stationary iterations. As a result, the mixed-precision IR requires the same number of stationary iterations (in the lower precisions) to obtain the double precision accuracy of the solution as the uniform double precision stationary iterations. This provides the potential to use lower-precision for most of the iterations while maintaining the same convergence rate. We study the mixed-precision capabilities in open-source software packages Trilinos to enable this mixed-precision solver in practice.
\end{abstract}

\section{Introduction}\label{sec:intro}
The use of stationary iterations provides a simple but powerful solver method used for real applications (for example, as a stand-alone linear solver or as a smoother in multi-grid preconditioner). On modern computers (for example, on a GPU), the performance of the iterative solver is often limited by the memory bandwidth, if not by the latency. In this contribution, we explore the use of lower-precision arithmetic to improve the performance of the iterative solver by reducing the amount of data required by the solver to move between the memory hierarchy.

We study, in particular, mixed precision iterative refinement (IR), where the lower-precision stationary iteration is used to compute the correction to the current approximate solution. The solution is then refined by accumulating the correction to the solution in the working precision. We focus on the specific use cases of obtaining double precision accuracy of the solution using either single or half precision for the stationary iterations. We discuss the conditions required to ensure that the solution converges to double precision accuracy and the expected convergence rate of the relative residual norm in this mixed-precision scheme. For example, we show that under some assumptions (e.g., the coefficient matrix is not singular in the inner lower precision; see~\cite{Moler:1967}), we expect that 
\begin{itemize}
\item
the relative residual norm using uniform double precision stationary iterations or the mixed-precision IR converges at the same linear rate with respect to the stationary iterations, and

\item
as a result, the total number of lower-precision stationary iterations required by the mixed-precision IR to obtain the double precision accuracy of the solution is the same as the number of iterations required by the uniform double precision stationary iterations (assuming that the refinement is performed before the inner iteration stagnates). 
\end{itemize}
Hence, we can potentially use lower-precision for most of the iterations while maintaining the same convergence rate.
We study the mixed-precision capabilities in open-source software packages Trilinos~\cite{TrilinosPaper} to enable this mixed-precision solver in practice.

For most of our discussion, we focus on obtaining the double-precision accuracy using the inner-iteration in single precision, though we present experimental results with other combinations of precisions and the extension of our discussion to these cases should be trivial. In order to distinguish the matrices or vectors stored in different precisions, we use $A_d$, $A_s$, and $A_h$ to denote the matrix stored in double, single, and half precisions, while $\epsilon_d$, $\epsilon_s$, and $\epsilon_h$ are the machine epsilons for double, single, and half precisions, respectively.

\section{Related Work}

Because of the ongoing hardware trends~\cite{Abdelfattah:2020,Higham:2022}, the interests in mixed-precision IR to utilize lower-precision arithmetic has grown, and its numerical behavior and performance have been studied and analyzed. In most of these studies, factorization methods (direct or approximate) and or the Krylov methods in lower precision are used to compute the solution correction. If the solver performance is compute-bound (e.g., the large dense matrix factorization), using the lower-precision can improve the solver performance because the current computers deliver the lower-precision arithmetic at higher performance. If the solver performance is memory-bound (e.g., the iterative solvers), using the lower-precision will reduce the amount of data movement through the memory hierarchy and provide the potential to improve the solver performance. In this paper, we focus on iterative methods.

One observation from the previous studies is that because the Krylov methods are global optimizers, after the solution is refined, the iteration needs to be restarted in order to solve the next residual system. This often slows the convergence compared to running the solver in the uniform working precision without restarts. This is why these studies focused on the long-recurrence Krylov solvers such as GMRES~\cite{SaadSchultzGMRES} because in order to reduce the computational and memory costs associated with the long recurrence iteration, these solvers need to restart the iterations and this allows the mixed-precision IR to refine the solution at restart. For example, in the mixed-precision IR with GMRES, the correction is computed by the GMRES iteration in lower precision and used to refine the solution in higher precision at restart, providing the potential to obtain the same convergence rate as the restarted GMRES in the uniform working precision (which is a robust method for solving general problems and is widely used for many real applications).  This approach dates back to a paper published by Turner and Walker in 1992~\cite{Walker:1992}, but in recent years, it has gained more attention because of the recent hardware trends~\cite{Amestoy:2022,Amestoy:2021,CarsonHighamNewAnalysis,CarsonIR3Precision,LindquistGMRES,Yamazaki:2022}.

Nevertheless, even for these restarted Krylov solvers, if the solution converges to the maximum attainable accuracy in the lower precision within the restart cycle, either the convergence will stagnate or the iteration needs to be restarted more frequently. This will likely lead to more iterations needed by the mixed-precision IR to obtain the desired solution accuracy than the uniform-precision restarted Krylov solvers in the working precision. Hence, in practice, there is often a trade-off between the reduction in the iteration time and the increase in the iteration count when the lower-precision is used. Furthermore, it is a challenge to integrate mixed-precision IR into short-recurrence Krylov solvers, like CG~\cite{HestenesCG} (which is a popular method for solving symmetric positive definite problems) without degrading the global convergence rate. Finally, these solvers are typically combined with a preconditioner to improve the convergence rate, and in the mixed-precision IR, the effects of the the lower-precision on the quality of the preconditioner may need to be considered.

While Krylov solvers are very powerful methods, in this contribution, we focus on stationary iterations. Compared to the Krylov solvers, the stationary iteration is a local optimizer and its convergence rate is slower. Nevertheless, it is used in real applications either as a stand-alone linear solver or as smoother for multi-grid solvers. Moreover, as we discuss in this paper, the convergence rate of the stationary iteration is not affected by the refinement steps, and the mixed-precision IR is likely to converge to the desired double precision accuracy with the same number of (lower-precision) stationary iterations as the standard stationary iteration in the uniform double precision. This provides the potential to use lower-precision for the majority of iterations while maintaining the same convergence rate as the standard iterations in uniform working-precision.

\section{Algorithm}

Figure~\ref{algo:fixed} shows the pseudocode of the stationary iteration studied in this report for solving the linear system,
\[
  A x = b.
\]
It is based on the matrix splitting $A = M - N$, where we assume that both matrices $A$ and $M$ are nonsingular (in the lower precision), and that the spectral radius of the iteration matrix is less than one (i.e., $\rho(M^{-1}N) = \rho(I - M^{-1}A) < 1$). Hence the backward error of the stationary iteration converges~\cite{Higham:1993}; see also the classical book~\cite{varga-62}.\footnote{The iteration matrices $M^{-1}N$ and $NM^{-1}$ for the error and the residual vectors, respectively, are similar and have the same spectrum. When $\rho(M^{-1}N) < 1$, the error and residual norms may initially increase before they start decreases with the convergence rate bounded by $\rho(M^{-1}N)$. If $\|NM^{-1}\| < 1$ or $\|M^{-1}N\| < 1$, then the residual or error norm is guaranteed to monotonically decrease, respectively.}
In our discussion, we often refer to $M^{-1}$ as a preconditioner for the fixed-point iterations.

\begin{figure}
\centering
\footnotesize
\begin{subfigure}[t]{.35\linewidth}
\fbox{\begin{minipage}{.9\linewidth}
  \input{codes/fixed-uniform}
\end{minipage}}
\caption{Stationary iteration in single precision.\label{algo:fixed}}
\end{subfigure}
\quad\quad
\begin{subfigure}[t]{.45\linewidth}
\fbox{\begin{minipage}{.9\linewidth}
  \input{codes/fixed-mixed}
\end{minipage}}
\caption{Mixed-precision iterative refinement.\label{algo:mixed}}
\end{subfigure}
\caption{Mixed-precision iterative refinement for solving $Ax=b$ in double precision where the stationary iteration in single precision is used to compute the correction to the current approximate solution in double precision. 
In the pseudocode, the subscripts, $_{d}$ and~$_{s}$, indicate the precisions, double or single, respectively, used for storing the matrix or vector.\label{algo1}}
\end{figure}

Figure~\ref{algo:mixed} then shows the mixed-precision IR, where the stationary iteration in the lower precision is used as the inner iteration to compute the solution correction. With our assumption that the matrix $A$ is nonsingular in the lower precision (i.e., $\kappa(A) < \epsilon_s^{-1}$ when the iteration is performed in single precision), the solution of the outer iterative-refinement converges to double precision accuracy~\cite{Moler:1967}. In other words, the matrix splitting determines the convergence rate of the inner stationary iteration, while the condition number of $A$ determines the convergence rate of the outer refinement steps.

We make a couple of remarks about this mixed-precision IR: 
\begin{itemize}
\item 
Since we set the initial approximate solution to be zero (Line 10 of Figure~\ref{algo:mixed}), the residual vector computation for the first stationary iteration is not necessary (Line 3 in Figure~\ref{algo:fixed}). Hence, the only computational overhead of the refinement step is the accumulation of the correction to the current approximate solution (Line 15 of Figure~\ref{algo:mixed}).

\item
The outer IR steps can be seen as the stationary iteration with the matrix splitting $A_d = M_d - N_d$, where $M_d = A_s$ is the matrix $A$ stored in single precision, while the inner stationary iteration is based on the matrix splitting $A_s = M_s - N_s$. Hence, mixed-precision IR can be considered as a nested stationary iteration with the corresponding induced matrix splitting~\cite{Lanzkron:1990,Nichols:1973}.
\end{itemize}

It is also possible to have nested refinement steps with more than two precisions. For example, we can have an inner stationary iteration in half precision with the refinement into a single-precision solution, and once the solution of single-precision accuracy is obtained, we perform the refinement into a double-precision solution (i.e., using the matrix splits $A_d = A_s - N_d$, $A_s = A_h - N_s$, and $A_h = M_h - N_h$). As we discuss below, while the stationary iteration in the lower precision should converge with the same linear rate, the condition number of the matrix needs to be less than $\epsilon_h^{-1}$ for the iterative refinements to converge. Nevertheless, compared to the two-precision IR, even though the stationary iteration in half precision will reach its maximum attainable accuracy in fewer iterations, requiring more refinement steps, this three-precision IR allows us to utilize the lower precisions in more iterations (e.g., the number of refinement steps in double precision will be the same in both two-precision and three-precision IR, but the two-precision IR performs the stationary iteration in single precision, while the three-precision IR iterates in half precision). We will show numerical experiments with such three-precision nested refinement schemes with Trilinos (in Section~\ref{sec:experiments}).

Our theoretical discussions and bounds assume that the type-casting between the precision maintains necessary information and that the floating-operations in the lower precision do not lead to overflow or underflow (see Table~\ref{tab:precision} for properties of different numerical precisions). For instance, to enhance the numerical stability of the mixed-precision scheme in practice (e.g., to avoid the small entries of the single-precision residual vector being type-casted to zero in half precision), we scale the input and output vectors, $r_d$ and $e_d$, in the working precision (Lines 11 and 14 in Figure~\ref{algo:mixed}). In our experiments, we normalized the residual vector in the working precision before type-casting to the lower precision, but other scaling approaches may be also effective; see, e.g.,~\cite{Higham:2019}. We will see the effects of scaling in Section~\ref{sec:experiments}, where we show our numerical results with Trilinos.

\begin{table}[!htbp]
\centerline{
\begin{tabular}{l|llll}
        & \multicolumn{1}{c}{fp64} & \multicolumn{1}{c}{fp32} & \multicolumn{1}{c}{fp16} & \multicolumn{1}{c}{bf16}\\
\hline
maximum & $1.80 \cdot 10^{308}$  & $3.40 \cdot 10^{38}$  & $6.55 \cdot 10^{4}$  & $3.39 \cdot 10^{38}$\\
minimum & $2.22 \cdot 10^{-308}$ & $1.17 \cdot 10^{-38}$ & $5.96 \cdot 10^{-8}$ & $1.18 \cdot 10^{-38}$\\ 
machine epsilon & $2.22 \cdot 10^{-16}$  & $1.19 \cdot 10^{-7}$  & $9.77 \cdot 10^{-4}$ & $7.81 \cdot 10^{-3}$\\
\end{tabular}}
\caption{Properties of Numerical Precisions.}
\label{tab:precision}
\end{table}   

\section{Convergence of mixed-precision IR}

In this section, we recall the convergence rate of mixed-precision IR and an appropriate stopping criterion for the inner iteration such that the outer mixed-precision IR converges to double-precision accuracy with the minimum number of refinements.

In~\cite{Higham:1993} it is shown that the stationary iteration shown in
Figure~\ref{algo:fixed} is norm-wise backward stable. Hence, on Line~12 of Figure~\ref{algo:mixed}, the inner iteration is capable of computing the solution with the following backward error in single precision
\[
   \frac{\|r_s - A_s e_s\|}{\|r_s\| + \|A_s\| \|e_s\|} = c_s \epsilon_s + \mathcal{O}(\epsilon_s^2).
\]
Hence, by the development in~\cite{Moler:1967}, the forward-error with the mixed-precision IR shown in Figure~\ref{algo:mixed} converges as
\begin{equation}\label{eq:forward-error}
   \frac{\|x_d^{(k)} - x\|}{\|x\|} = \left\lbrack c_s \kappa(A_d) \epsilon_s \right\rbrack^k \hspace{.3cm} (+ c_2 \epsilon_s + c_3 \kappa(A_d)\epsilon_d).
\end{equation}

If we assume that the first term is dominant in~\eqref{eq:forward-error}, then
in order to obtain the following double-precision solution accuracy (e.g., obtained by running the stationary iteration in uniform double precision), 
\[
   \frac{\|x_d^{(k)} - x\|}{\|x\|} = c_d \kappa(A_d) \epsilon_d,
\]
we will require $n_{\mbox{\scriptsize ref}}$ refinements given by
\[
  n_{\mbox{\scriptsize ref}} = \left\lceil \frac{52 - c(A_d)}{23 - c(A_s)} \right\rceil + c_{ds}
\]
because $\epsilon_d = 2^{-52}$ and $\epsilon_s = 2^{-23}$, where the constant scalars are given by $c(A_d) = \log_2(c_d \kappa(A_d))$ and $c_{ds} = 1/(1+\log_2(c_s)) + \log_2(c_d)/(23 - c(A_s)+\log_2(c_s))$.

For example, assuming the condition numbers, $\kappa(A_s)$ and $\kappa(A_d)$, are about the same, and ignoring the constant $c_{ds}$, then with $\kappa(A) = 2$, we need about three refinements to obtain the solution in double precision, while
if $\kappa(A) = 2^{21} \approx 2\times10^6$ (which is still less than $1/\epsilon_s \approx 8.3\times10^6$), then we need 16 refinements.

\begin{figure}
\centerline{
  \begin{subfigure}[b]{.8\linewidth}
  \includegraphics[width=0.9\textwidth]{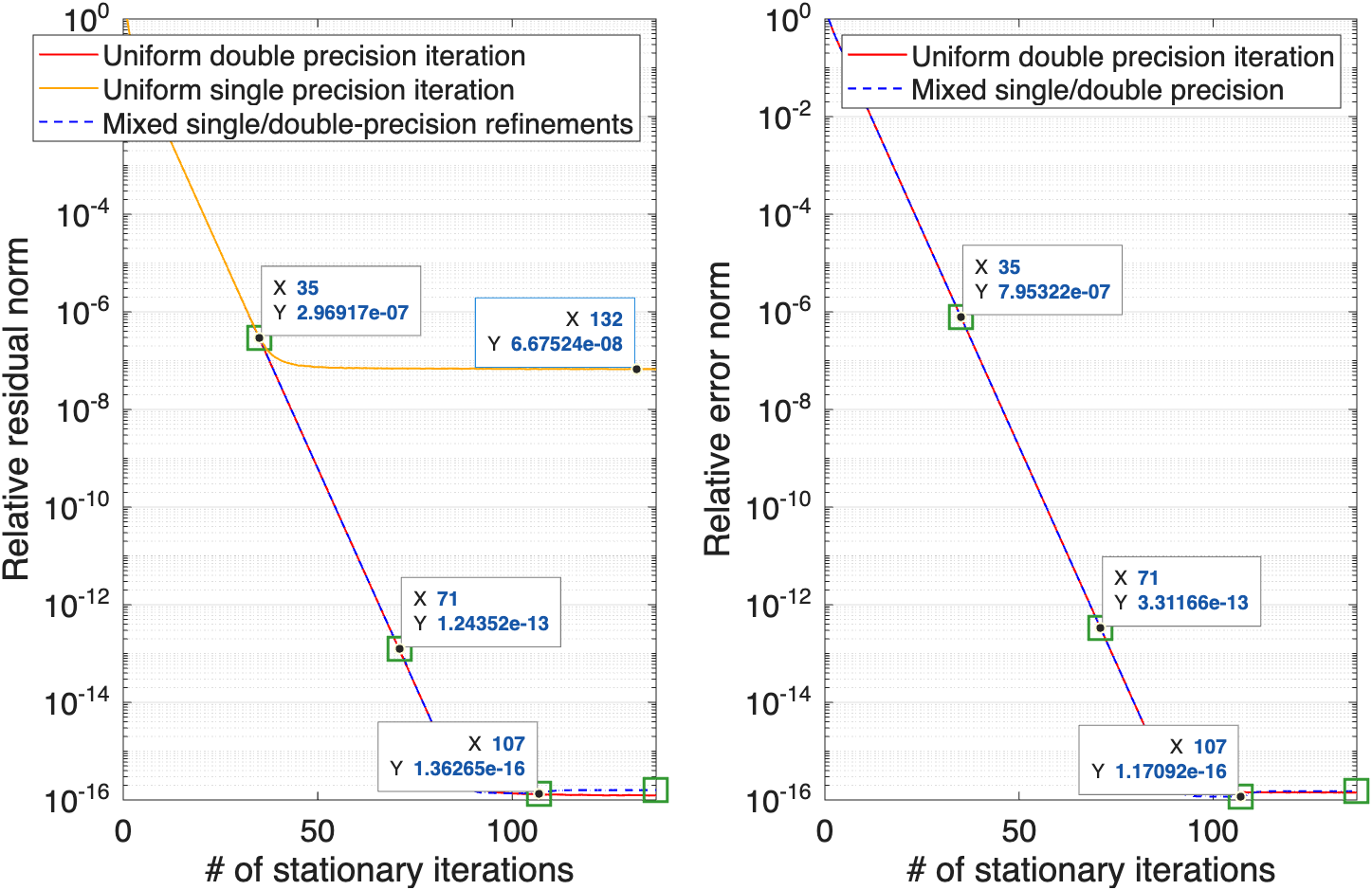}
  \caption{$\alpha = 1.0$, $\rho(M^{-1}N)=0.64$, and $\kappa(A) = 8.9$.}
  \end{subfigure}
}
\medskip
\centerline{
  \begin{subfigure}[b]{.8\linewidth}
  \includegraphics[width=0.9\textwidth]{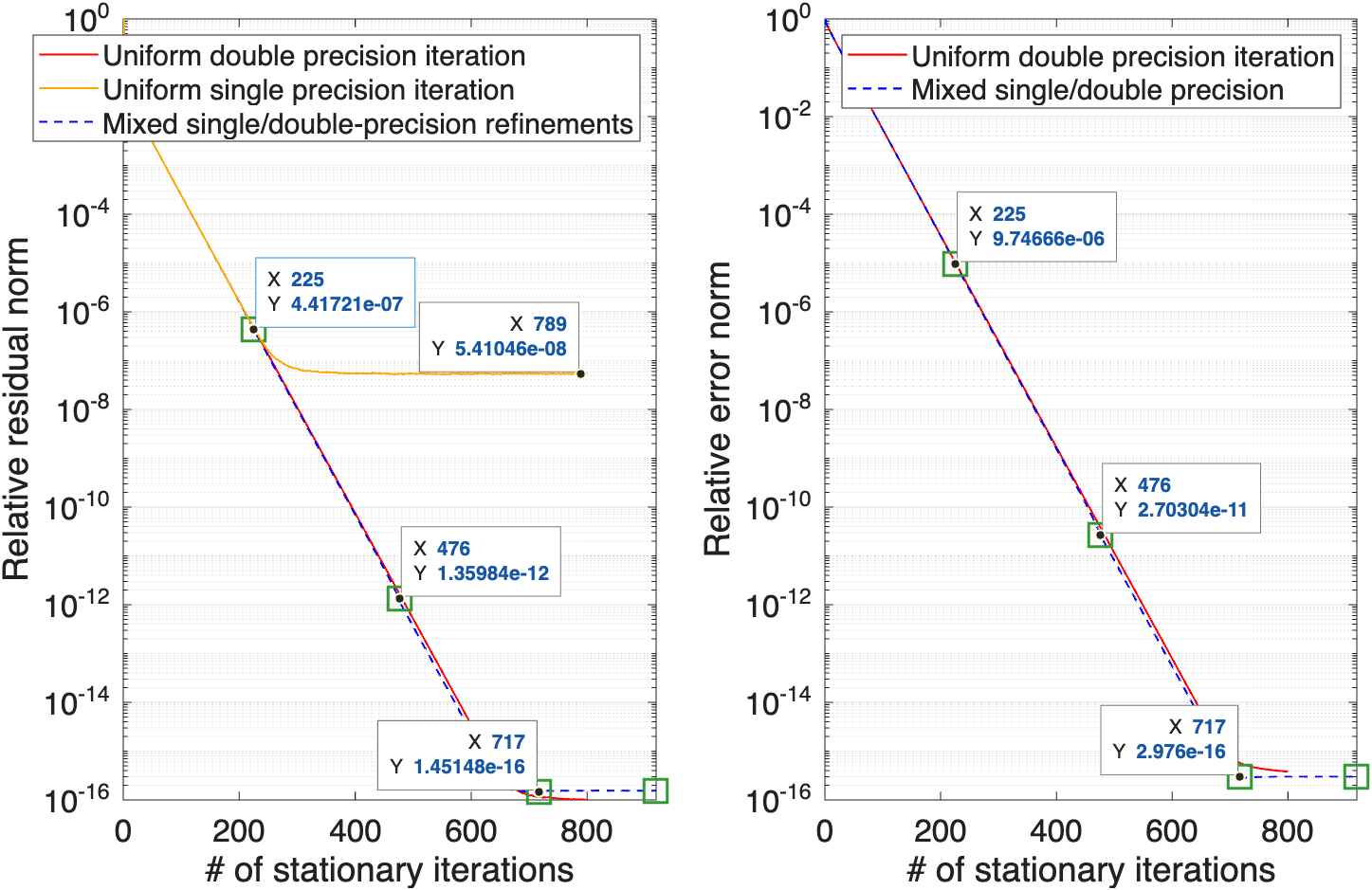}
  \caption{$\alpha = 0.1$, $\rho(M^{-1}N)=0.95$, and $\kappa(A) = 7.94 \times 10^1$.}
  \end{subfigure}
}
\caption{Convergence history of the relative residual norm with mixed-precision iterative refinements for ``shifted'' 2D Laplace, $L - \alpha I$, of dimension $100^2$ ($\sigma_1(L) = 7.998$ and $\sigma_n(L)=0.001934870832048$). The stationary iteration is based on Forward Gauss-Seidel and stopped for refinement when $\|b - Ax^{(i)}\|_{\infty}$ is less than $\epsilon\lbrack\|b\|_{\infty} + \|A\|_{\infty}\|x^{(i)}\|_{\infty}\rbrack$, and the green square markers in the figure show where the refinements were performed. The residual norms are explicitly computed at each iteration as $\|b - A (x_d + e_d)\|_2$.\label{fig:converge}}
\end{figure}

\begin{figure}
\centerline{
  \begin{subfigure}[b]{.8\linewidth}
  \includegraphics[width=0.9\textwidth]{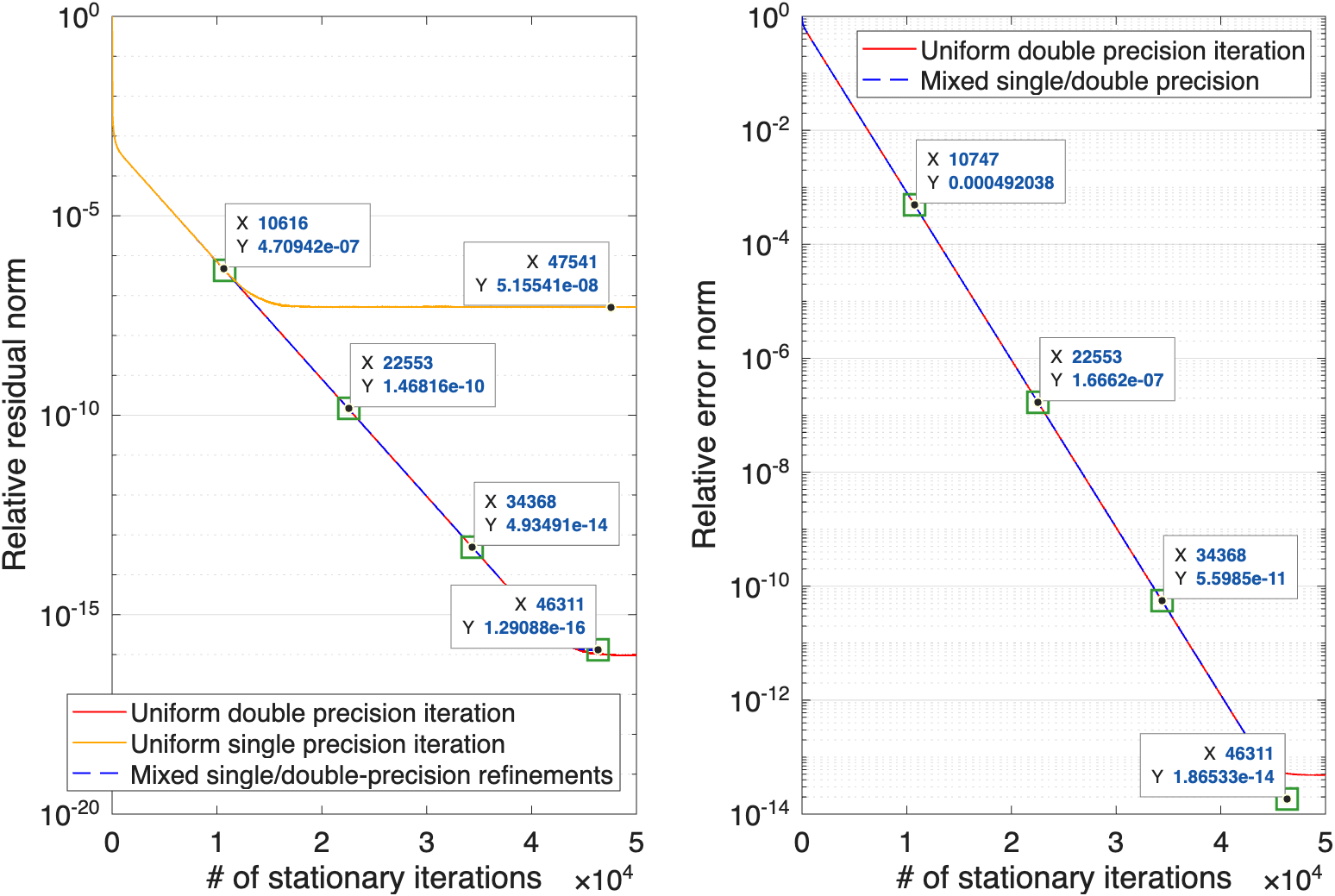}
  \caption{$\alpha = 0.0$, $\rho(M^{-1}N)=0.999$, and $\kappa(A) = 4.13\times10^3$.   \label{fig:converge-2a}}
  \end{subfigure}
}
\caption{Convergence history of the relative residual norm with mixed-precision iterative refinements for ``shifted'' 2D Laplace, $A - \alpha I$, of dimension $100^2$ ($\sigma_1(A) = 8.998$ and $\sigma_n(A)=1.001934870832048$). The stationary iteration is based on Forward Gauss-Seidel and stopped for refinement when $\|b - Ax^{(i)}\|_{\infty}$ is less than $\epsilon\lbrack\|b\|_{\infty} + \|A\|_{\infty}\|x^{(i)}\|_{\infty}\rbrack$, and the green square markers in the figure show where the refinements were performed. The residual norms are explicitly computed at each iteration as $\|b - A (x_d + e_d)\|_2$.\label{fig:converge-2}}
\end{figure}

\paragraph{When to refine the solution?}
Figures~\ref{fig:converge} and \ref{fig:converge-2} show the convergence histories of the relative residual norms in MATLAB.
For these experiments, we used forward Gauss-Seidel, $M=\mbox{tril}(A)$, for the matrix $A = L + \alpha I$ with the Laplace matrix $A$ on 2D 100-by-100 square grid,
and we stopped the stationary iteration for refinement when 
\begin{equation}\label{eq:inner-stop}
  \|b_s - A_sx_s^{(i)}\|_{\infty} \le \tau, 
\end{equation}
  where 
\begin{equation}\label{eq:tau}
  \tau = \epsilon_s\left(\|b_s\|_{\infty} + \|A_s\|_{\infty}\|x_s^{(i)}\|_{\infty}\right),
\end{equation}
which looked to be a good stopping criterion in these experiments. 

We emphasize that $b_s$ and $x_s^{(i)}$ in \eqref{eq:inner-stop} are the right-hand-side and solution vectors for the inner stationary iteration, and hence $b_s$ is the residual norm after the $(k-1)$ refinements and $x_s^{(i)}$ is the correction computed by the $i$th inner iteration, i.e.,
\[
   b_s := r_d^{(k-1)} \quad\mbox{ and }\quad x_s^{(i)} := e_s^{(k,i)},
\]
where $e_s^{(k,i)}$ is the correction computed by the $i$th inner iteration for the $k$th refinement. Hence, the inner stopping criterion is based on the backward error for solving the $k$th residual system and is given by
\begin{equation}\label{eq:inner-res}
   \frac{\|r^{(k-1)} - A e^{(k,i)}\|_{\infty}}{\|r^{(k-1)}\|_{\infty} + \|A\|_{\infty}\|e^{(k,i)}\|_{\infty}},
\end{equation}
and it is not the relative residual norm for the original system,
\begin{equation}\label{eq:outer-res}
   \frac{\|b - A x^{(k,i)}\|_{\infty}}{\|b\|_{\infty} + \|A\|_{\infty}\|x^{(k,i)}\|_{\infty}}.
\end{equation}
This distinction becomes important for the remaining sections.

These numerical studies suggest that the residual norm converges at the same linear rate using the mixed-precision IR as the uniform double precision stationary iterations as long as the refinement is performed before the inner iteration stagnates. In addition, as we perform more inner iterations before the refinement, the residual norm is reduced more at each IR step and a fewer refinements in the higher precision are needed to obtain the desired double-precision accuracy of the solution. Hence, it is important to use an appropriate stopping criterion (if it is too small, the inner iteration could stagnate, while using a larger criterion will increase the number of required refinements in higher precision). We continue the discussion about the convergence plots in the following sections.

\section{Linear convergence of backward error with mixed-precision stationary iterations}
In Figures~\ref{fig:converge} and \ref{fig:converge-2}, with the mixed-precision IR, the residual norm for the original system converged at the same linear rate as the double-precision stationary iteration. To understand this, in this section, we discuss the bound on the residual norm convergence rate with respect to the lower-precision stationary iteration in the mixed-precision IR, compared to the standard uniform-precision stationary iteration.

For the discussion in this section, we ignore the effects of round-off, which we discuss in the next section. In addition, since we focus on the residual norm in double precision with the stationary iteration in single precision, we drop the subscripts $_d$ and $_s$, which should be clear from the context. For example, we let $e^{(k,i)}$ denote the computed error correction vector in single precision (and then casted to double precision) at the $i$th inner iteration for the the $k$th outer refinement step, and $x^{(k,i)}$, and $r^{(k,i)}$ are the corresponding approximate solution and residual vectors in double precision, respectively. In particular, $r^{(k,0)} := b - Ax^{(k,0)}$ is the right-hand-side vector for the residual system, $Ae=r^{(k,0)}$, solved by the inner stationary iteration for the $k$th outer refinement step. 

\paragraph{Absolute Residual Norms.}
For the $k$th refinement step, we solve the $k$th 
\linebreak
 \underline{residual system}, $A e = r^{(k,0)}$, using the stationary iteration in \underline{single precision}, and the residual vector at the $i$th iteration is given by
\begin{equation}\label{eq:inner-residual}
   r^{(k,0)} - A e^{(k,i)}.
\end{equation}

We see that this inner residual vector is the outer residual vector $r^{(k,i)}$ for solving the \underline{original linear system}, $Ax=b$, where the approximate solution is updated by accumulating the correction vector $e^{(k,i)}$ into the current approximation $x^{(k,0)}$ in \underline{double precision}, i.e.,
\begin{eqnarray}
\nonumber
   r^{(k,0)} - A e^{(k,i)} & = & \left(b - A x^{(k,0)}\right) - A e^{(k,i)} \\
\nonumber
                           & = & b - A \left(x^{(k,0)} + e^{(k,i)}\right) \\
\nonumber
                           & = & b - A x^{(k,i)} \\
\label{eq:outer-residual}
                           & = & r^{(k,i)}.
\end{eqnarray}

The convergence rate of the norm of the residual vector~\eqref{eq:inner-residual} with the stationary iteration (in single precision) is bounded by  
$\|M_s^{-1}N_s\|$ (which is of course an upper bound for $\rho(M_s^{-1}N_s)$)
and is linear. Therefore, the convergence rate of the residual norm $\|r^{(k,i)}\|$ of \eqref{eq:outer-residual} for the original system (in double precision) is also expected to be linear with respect to the stationary iterations.

In the next section, we discuss how the round-off errors could affect the computed residual norms, e.g.,
\begin{itemize}
\item
The numerical difference between the residual norms \eqref{eq:inner-residual} in single precision and \eqref{eq:outer-residual} in double precision.
\item
The numerical difference between the spectral radius $\rho(M_s^{-1}N_s)$ in single precision and the spectral radius $\rho(M_d^{-1}N)$ in double precision (e.g., the bounds on the residual norm convergence rates with the single and double precision stationary iterations, respectively).
\end{itemize}
But in this section, we next look at the relative residual norm.

\paragraph{Relative Residual Norm.}
As we have discussed in the previous sections, the inner and outer \underline{absolute} residual norms are (numerically) the same and converge linearly with the stationary iteration. In addition, for each refinement step, the inner stationary iteration is backward stable and can deliver the \underline{inner relative} residual norm~\eqref{eq:inner-res} in the order of inner machine epsilon. However, the \underline{outer relative} residual norm, or the backward error, may be reduced more by the first refinement step than the rest of refinement steps.\footnote{As we discussed in Section~\ref{sec:intro}, the outer refinement step can be also seen as stationary iteration and its convergence rate is bounded by $\rho(A^{-1}_sN_d)$ and linear. However, for the first refinement step, the inner and outer right-hand-side vectors are the same, and the first refinement step behaves differently from the rest and can converges faster.}

In particular, while the normwise backward error for the original system is
\begin{equation}\label{eq:backward-error-1}
  \frac{\|b - Ax^{(k,i)}\|}{\|A\|\|x^{(k,i)}\| + \|b\|},
\end{equation}
the backward error for the $k$th residual system solved by the inner stationary iteration is
\begin{equation}\label{eq:inner-residual2}
  \frac{\|r^{(k,0)} - A e^{(k,i)}\|}{\|A\|\|e^{(k,i)}\| + \|r^{(k,0)}\|} = \frac{\|b - A x^{(k,i)}\|}{\|A\|\|e^{(k,i)}\| + \|r^{(k,0)}\|}.
\end{equation}

Since the stationary iteration is normwise backward stable, the inner iteration should be able to compute the correction $e^{(k,i)}$ such that the norm of the inner relative residual~\eqref{eq:inner-residual2} is in the order of machine epsilon $\epsilon_s$, i.e.,
\begin{equation}\label{eq:resnorm_k}
   \|b - A x^{(k,i)}\| = c_s \epsilon_s (\|A\|\|e^{(k,i)}\| + \|r^{(k,0)}\|).
\end{equation}
To obtain a bound on the backward error~\eqref{eq:backward-error-1} for the original system,
we divide both sides of \eqref{eq:resnorm_k} by $\|b\| + \|A\|\|x^{(k,i)}\|$ and obtain
\begin{equation}\label{eq:backward-error-2}
  \frac{\|b - A x^{(k,i)}\|}{\|b\| + \|A\|\|x^{(k,i)}\|} = c_s \epsilon_s \frac{\|A\|\|e^{(k,i)}\| + \|r^{(k,0)}\|}{\|b\| + \|A\|\|x^{(k,i)}\|}.
\end{equation}
Now, we study~\eqref{eq:backward-error-2} to bound the attainable backward error \eqref{eq:backward-error-1} for the original system at each refinement step.

First, we bound the first term $\|e^{(k,i)}\|$ of the numerator on the left-hand-side in~\eqref{eq:backward-error-2}. As discussed for~\eqref{eq:forward-error}, after the $k-1$ refinements, the forward error should be bounded as
\[
 \|e^{(k-1)}\| = \left[ c_1 \epsilon_s \kappa(A) \right]^{k-1}\|x\|,
\]
and since the norm of the correction term $e^{(k,i)}$ (which is computed by the $i$th stationary iteration for the $k$th refinement) is expected to be smaller than $\|e^{(k-1)}\|$, we have
\begin{eqnarray}\label{eq:enorm}
\|e^{(k,i)}\| \le \left[ c_1 \epsilon_s \kappa(A) \right]^{k-1}\|x\|.
\end{eqnarray}

Next, we bound the second term $\|r^{(k,0)}\|$ of the numerator. Because the stationary iteration is backward-stable, after the first refinement,
the right-hand-side vector $r_2^0$ for the second residual system (i.e., $k=2$) is bounded as
\begin{equation}\label{eq:rnorm_1}
  \|r^{(2,0)}\| = c_s \epsilon_s(\|b\| + \|A\|\|x^{(2,0)}\|).
\end{equation}

So, by substituting \eqref{eq:enorm} and \eqref{eq:rnorm_1} into \eqref{eq:resnorm_k}, we obtain the following bound on the residual norm at the second refinement (i.e., $k=2$),
\begin{eqnarray}
\nonumber
  \frac{\|b - A x^{(2,i)}\|}{\|b\| + \|A\|\|x^{(2,i)}\|}
  & \le  & c_3 \epsilon_s^2 
  \left[
      \kappa(A) \frac{\|A\|\|x\|}{\|b\| + \|A\|\|x^{(2,i)}\|}
      + \frac{\|b\| + \|A\|\|x^{(2,0)}\| }{\|b\| + \|A\|\|x^{(2,i)}\|}
  \right] \\
\nonumber
  & \le & \epsilon_s^2 \left(c_4\kappa(A) + c_5\right),
\end{eqnarray}
where $c_4 = c_3 \sup_i(\|A\|\|x\|/(\|b\| + \|A\|\|x^{(2,i)}\|))$ and
\\
 $c_5 = \sup_i((\|b\| + \|A\|\|x^{(2,0)}\|)/(\|b\| + \|A\|\|x^{(2,i)}\|))$.

If we drop $\epsilon_s^2 c_5$ term, at the $k$th refinement step, we recursively should have
\[
  \frac{\|b - A x^{(k)}\|}{\|b\| + \|A\|\|x^{(k)}\|}  \le  \epsilon_s \left(c_4 \epsilon_s\kappa(A)\right)^{k-1}.
\]
Similarly, our stopping threshold $\tau$ in~\eqref{eq:tau}, which is derived based on the backward error for the $k$th \underline{residual system}, will have the same $\kappa(A)$ factor when it is converted to the \underline{original system}.

To summarize our discussion:
\begin{itemize}
\item
Instead of using a vector with specific or random numerical values, we initialize the approximate solution for the outer IR to be zero (i.e., $x_d^{(0)}=0$). As a result, for the first refinement step, the backward error of the inner stationary iteration is the backward error for the original system (i.e., $r_s=b$). Hence, we expect that the stationary iteration will compute the solution with the backward error $\mathcal{O}(\epsilon_s)$ for the first refinement. After the refinement, we expect the backward error to continue converging linearly with the stationary iteration.
\item
However, for the remaining refinements, instead of $\mathcal{O}(\epsilon_s)$, the backward error would be reduced only by a factor of $\mathcal{O}( \epsilon_s\kappa(A))$, where the stationary iteration will exit for the refinement after fewer iterations than that did for the first refinement. 
\begin{itemize}
\item If the condition number of $A$ is greater than $\epsilon_s^{-1}$, then we expect the residual norm to stagnate after the first refinement. \ichi{it will be really nice to experiment, e.g., how does the stationary iteration for the second refinement behave. I guess the rel. res. norm will follow the single-precision curve, while the forward error will be flat.}
\end{itemize}
\item 
At each remaining refinement step, though the backward error is reduced by the smaller factor $\cal{O}(\epsilon_s\kappa(A))$ than $\cal{O}(\epsilon_s)$ for the first refinement,
the forward error is reduced by the same factor as that for the first refinement. This is because for the refinement step to reduce the forward error by $\epsilon\kappa(A)$, it only requires for the stationary iteration to solve the \underline{residual system} in the backward stable manner, and when we convert the backward error for the residual system to the backward error for the original system, the residual norm is amplified by $\kappa(A)$.
\end{itemize}

Figure~\ref{fig:converge-2} shows that after the first refinement, the residual norm is only reduced by a factor of about $3.2\times10^{-4}$, which is $\mathcal{O}(\epsilon_s \kappa(A))$. The number of iterations required for the remaining refinement does not look smaller than that for the first refinement, but there is an initial sharp drop in the residual norm, which may have contributed in the relatively small number of iterations for the first refinement.

Overall, we expected the mixed-precision IR to converge to the double-precision accuracy with the same number of stationary iterations in the lower precision as the uniform-precision stationary iteration in the working precision (assuming that the stationary iteration is terminated for refinement before it stagnates). The only exception is that the final stationary iteration (which obtains the maximum attainable accuracy) may not be able to reduce the residual norm at the same rate, leading to slower convergence (e.g., potentially $n_{\mbox{\scriptsize ref}}$ additional iterations). Using a larger stopping criteria may avoid this stagnation but may lead to more refinement steps in higher precision.

\section{Effects of Round-off Errors}
\label{sec:single_vs_double}

In this section, we discuss the effects of the round-off errors on the convergence rate of the mixed-precision IR. 

\paragraph{Effects of round-off errors on backward errors.}
Since stationary-iteration is backward stable in the presence of round-off errors~\cite{Higham:1993}, the accumulation of the round-off errors in the computed residual norm should be relatively small. Nevertheless, we discuss the effects of the round-off errors on the computed residual norms.

According to~\cite{Higham:1993},
in the presence of round-off error, the norm of the computed residual norm from the $i$th stationary iteration is bounded as
\begin{eqnarray}
   \frac{\left\|b - Ax^{(i)}\right\|_{\infty}}{\|b\|_{\infty} + \|A\|_{\infty}\|x^{(i)}\|_{\infty}}
      & \le & \frac{\left\|\left(NM^{-1}\right)^i r_0\right\|_{\infty}}
                   {\|b\|_{\infty} + \|A\|_{\infty}\|x^{(i)}\|_{\infty}} + \|s_i\|_{\infty}
   \label{eq:bound-1}
\end{eqnarray}
where $NM^{-1}$ is the iteration matrix for the residual vector, and the norm of the accumulated round-off errors $s_i$ can be bounded by
\[
  \|s_i\|_{\infty} \le \sum_{k=0}^i \left\| NM^{-1} \right\|^k \left\|\left(I-NM^{-1}\right) t^{(i)}_{i-k}\right\|_{\infty}
\]
with
\[
  \|t^{(i)}_{k}\| \le c \epsilon \left(\frac{\||b| + |M| |x_{k+1}| + |N||x_k|\|_{\infty}}{\|b\|_{\infty} + \|A\|_{\infty}\|x^{(i)}\|_{\infty}}\right).
\]
The second term $\|s_i\|_{\infty}$ on the right side of~\eqref{eq:bound-1} with $\epsilon_s$ bounds the difference between the residual norms in double precision and single precision at each stationary iteration.

Hence, at $i$th iteration, the difference $\|s_i\|_{\infty}$ between the residual norms is 
\linebreak
bounded by
\begin{eqnarray}
\nonumber
\| s_i\|_{\infty} & \le & \left\|NM^{-1} \right\|_{\infty} \|s_{i-1}\|_{\infty} + \left\|I - NM^{-1}\right\|_{\infty}  \|t_i\|_{\infty}
\end{eqnarray}
If $\|NM^{-1}\|$ is small, the difference grows slowly.



\paragraph{Effects of precision on convergence rate.}

So far, we have shown that the backward error converges linearly with the stationary iteration in the lower precision, even in the presence of the round-off errors. However, its convergence rate is determined by the spectral radius $\rho(N_sM_s^{-1})$ in the lower precision, which can be smaller or larger than the spectral radius in the working precision $\rho(N_dM_d^{-1})$.

For instance, consider the following matrix $A_d$ stored in double precision,
\[
A_d = \left[
\begin{array}{cccc}
1.0 & 1.0\\
    & 1.0 & 1.0\\
    &     & 1.0 & 1.0\\
c_d &     &     & 1.0
\end{array}
\right]
\]
where $c_d$ is some constant scalar. Depending on the specific perturbation and rounding mode, when we cast $c_d$ to single precision, it could be rounded up to a larger value or down to a smaller value.

If we run the stationary iteration with the diagonal Jacobi preconditioner on this matrix, we obtain the iteration matrix,
\[
  M^{-1}N =
\left[
\begin{array}{cccc}
    & 1.0\\
    &     & 1.0\\
    &     &     & 1.0\\
c_d &     &     & 
\end{array}
\right]
\]
and its spectral radius is given by $\rho(M^{-1}N) = c_d^{1/4}$. Hence, if $c_d$ is rounded up or down in single precision, the spectral radius in single precision can be larger or smaller than that in double precision, respectively.\footnote{%
In this paper, we have focused on the asymptotic rate given by $\rho(M^{-1}N)$, but at $k$th iteration, the norm-wise backward error is bounded more specifically by $\rho(M^{-1}N)^k\kappa(V)$, where $\kappa(V)$ is the condition number or the eigenvectors of the iteration matrix, which can also differ in the different precisions.}

\ichi{..was going to show example in Matlab..}

Even under our assumptions (i.e., $\kappa(A)<1/\epsilon$ and $\rho(M^{-1}N)$ in the lower precision), the spectral radius in the lower precision can be larger or smaller depending on the matrix split and values. In our numerical experiments, the relative difference between the spectral radius in different precisions was small enough that the mixed-precision IR converged closely to the uniform double-precision iteration, allowing the mixed-precision IR to use lower precisions in the majority of iterations, while maintaining the convergence rate.

\section{Mixed-precision Capabilities in Trilinos}
\label{sec:experiments}

To study the performance of the mixed-precision IR in practice, we explored Trilinos~\cite{TrilinosPaper}, which consists of a set of open-source software packages designed to enable high-performance scientific or engineering simulations on the large-scale computers. To enable the portable performance over different computer architectures using a single code base, Trilinos software stack includes the software package called Tpetra~\cite{tpetra}, which implements the matrix and vector operations on a distributed-memory computer, and Kokkos~\cite{Kokkos} and Kokkos-Kernels~\cite{KK} that provide the portable layer to perform the matrix and vector operations on different node architectures and also the interfaces to the vendor-provided kernels (e.g., CuBLAS, CuSparse, and CuSolver on an NVIDIA GPU).

For our experiments, we used the fixed-point iteration implemented in the algebraic preconditioner package Ifpack2~\cite{Ifpack2} with the Block Tri-Diagonal Solver (BTDS) as our preconditioner. The original implementation of the BTDS in Trilinos is described in~\cite{Kim:2017}, but since then, it has been optimized for the large-scale computers with NVIDIA or AMD GPUs. It is considered to be one of the state-of-the-art implementations of the solver and used in large-scale real applications. For example, Sandia Parallel Aerodynamics Reentry Code (SPARC)~\cite{Wright:1998} uses Ifpack2 to solve linear problems on a structured 7-point stencil for 3D multi-physics simulations, where the BTDS is used as the line-preconditioner to solve the block-tridiagonal system along the $z$-dimension at each of the 2D $(x,y)$ grid points, in parallel. 

To build the mixed-precision solver with Trilinos for our experiments, we relied on the software package called Stratimikos~\cite{Stratimikos}, which provides the unified interfaces to the linear solvers and preconditioners in Trilinos and also includes the \texttt{HalfPrecision} operator class that internally type-casts the input matrices or vectors to the half the working precision (e.g., if the working precision is double or single precision, then it internally uses single or half precision, respectively), performs the operations in the internal lower precision, and then type-casts the outputs back to the working precision. Though this incurs the overhead associated with the type-casting (and does not exploit the potential mixed-precision kernels, which may be implemented through Kokkos-Kernels), it enables the mixed-precision solvers. For example, for our experiments, we combined the fixed-point iteration in double precision, which is implemented in Belos software package~\cite{belos}, with Ifpack2's BTDS preconditioner in single precision. Since Ifpack2's BTDS also performs the fixed-point iterations, we use Ifpack2 as our inner fixed-point iterations in the lower precision (e.g., in single, where BTDS becomes our low-precision preconditioner $M_s^{-1}$), while Belos's fixed-point iteration acts as our refinement steps in higher precision (e.g., double precision). Figure~\ref{algo:trilinos} illustrates this two-precision IR with Trilinos. Furthermore, we can precondition the double-precision Belos using the single-precision Belos with the half-precision Ifpack2 as the preconditioner, enabling the three-precision IR.

\begin{figure}
\centering
\fbox{\begin{minipage}{.6\linewidth}
  \input{codes/mixed-trilinos}
\end{minipage}}
\caption{Two-precision Iterative Refinement with Trilinos.\label{algo:trilinos}}
\end{figure}

\begin{figure}
\centerline{
  \includegraphics[width=.9\textwidth]{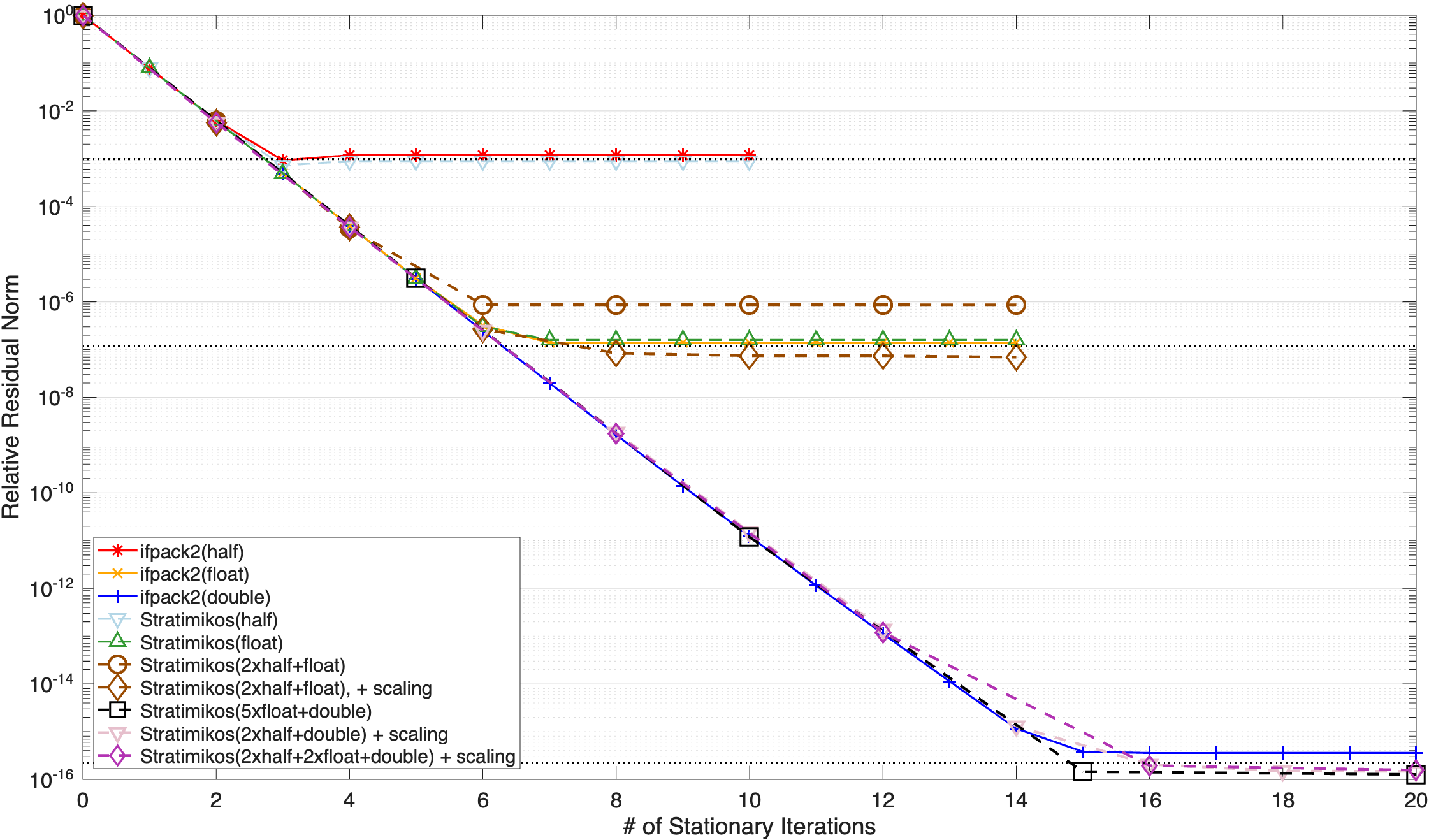}
}
\caption{\label{fig:trilinos}
Convergence results with the BTDS preconditioners in Trilinos for SPARC model problems: BTDS of Ifpack2 in single precision, combined with Fixed-point iteration of Belos in double precision for a 3D problem on 256-by-256-by-8 grid with 7 multi-physics defined on each grid.}
\end{figure}

Figure~\ref{fig:trilinos} shows the convergence behavior of the fixed-point iterations with the BTDS preconditioner for solving the 3D model problems for SPARC on 256-by-256-by-8 grids on an NVIDIA H100 GPU, where we have a 7-by-7 dense block on each grid point  (i.e., total of about 3.6 million unknowns). The BTDS was used to solve the block-tridiagonal system along the $z$-dimension (i.e., eight 7-by-7 blocks) on each of the 256-by-256 $(x,y)$ grid points in parallel. First, as we expected, the uniform-precision fixed-point iteration, in double, single, or half precision, converged to the corresponding machine precision (shown with the red $*$, orange $\times$, or blue $+$ markers with Ifpack2, respectively, and with the light blue or dark green triangle markers with Stratimikos to verify that two software packages obtain the equivalent convergence rate in the uniform-precision). Then, as we also expected, the mixed single-double iteration has also converged to the double-precision accuracy (shown with the black square markers), where we performed the refinement in double precision at every five single-precision iterations. However, as we can see in the figure, our initial mixed half-single iteration did not converge to the single-precision accuracy (shown with the brown circle markers), where we performed the refinement in single precision for every two iteration in half precision. One of the main reasons for this loss of accuracy was that when we cast the residual vector in single precision to half precision at a later stage of refinement, many of the vector entries were rounded down to zero, and the inner iteration could not provide further correction to the solution refinement. To improve the stability of the mixed-precision IR, our current implementation normalizes the residual vector before casting the vector to the lower-precision to perform the fixed-point iteration in the lower-precision (Lines 6 and 15 of Figure~\ref{algo:trilinos} with the normalization factor $\xi_d$). As we can see in the figure (shown with the brown diamond and pink lower-triangular markers), with the normalization, both mixed half-single and half-double iterations converged to the corresponding working precision accuracies.

We have also explored the nested-iteration capability in Stratimikos and constructed the mixed three-precision IR in half, single, and double precisions.  As we can see in the figure (with the purple diamond markers), this three-precision IR converged to the double-precision accuracy, where we performed the single-precision refinement for every two iterations in half precision and then performed the double-precision refinement at every two single-precision refinements (and hence for every four half-precision iterations). 
Compared to the mixed two-precision IR in half and double precision, which performs the double-precision refinements at every two half-precision iterations, this three-precision variant performs the double-precision refinement in every four half-precision iterations, while the rest of the refinements were performed in single precision. This provides the potential for the additional performance gain by using the lower precisions for some of the refinement steps, while maintaining the same convergence rate to obtain the double-precision accuracy of the computed solution.

\begin{table}
\centering
\begin{tabular}{l||rrr|rrr}
                        & \multicolumn{3}{c|}{block size = 8} & \multicolumn{3}{c}{block size = 11}  \\
                        & double & single & half           & double & single & half\\
\hline
Numerical factorization & 0.0026 & 0.0024 & 0.0057           & 0.0035 & 0.0035 & 0.0081\\
Iteration ($\times100$) & 0.1299 & 0.1092 & 0.2846           & 0.1794 & 0.1495 & 0.3231
\end{tabular}
\caption{Numerical factorization and iteration time in seconds using double, single, or half precision.\label{tab:trilinos}}
\end{table}

Just to show the current out-of-box performance, Table~\ref{tab:trilinos} shows the preconditioner construction and per-iteration time on the NVIDIA H100 GPU in double, single, or half precision. We have observed performance improvement using single precision, especially for the iteration time, where the single-precision iteration has obtained speedups of about $1.2\times$ over the double-precision (in addition to the numerical values, if the sparse-matrix format must store the column indices of the matrix non-zero entries, compared to using double precision, the amount of the data movement is reduced at most by $1.5\times$ using single precision and 32-bit integer for the numerical values and column indices, respectively). On the other hand, we have not seen the performance improvement using half precision. This is mainly because this mixed-precision capability is relatively new in Trilinos, especially with half precision, and requires additional performance optimization. For instance, we have observed that the atomic operations in half precision (which are critical components on a GPU, e.g., for dot-products, SpMV, or batched BLAS/LAPACK used for BTDS) are not well-supported on the GPU, yet. For this performance studies, we have casted the numerical value to single precision for certain atomic-add of the half-precision numerical values, which were causing significant performance degradation. Though the lower-precision has the potential to improve the performance, especially through the production-level software packages like Trilinos, this demonstrates the need for careful implementations in order to utilize the lower-precision efficiently in practice.

\section{Conclusion}

In this paper, we have studied the mixed-precision iterative refinement, where the stationary iteration in the lower precision is used to compute the correction to the current approximate solution. Compared to the Krylov solvers that have been used for other studies, the stationary iteration may be slower to converge but our study has shown that the convergence rate is not affected by the refinement (while the Krylov solver is a global optimizer and the iteration needs to be started at the refinement, often degrading the convergence rate). This allows us to use the lower-precision for most of the iterations without increasing the total number of iterations required for the solution to converge to the desired accuracy. Since the fixed-point iterations are used in real applications, this provide the potential to improve the solver performance, which is often bounded by the memory bandwidth if not by the latency. In addition, if the emerging computer does not maintain the relative performance of double precision arithmetic, compared to the lower-precision, some of the kernels required for the iterative solver could become compute bound in double precision. This makes the use of lower-precision even more attractive for such computers. We plan on further performance studies of the mixed-precision solvers in Trilinos, by resolving the current performance issues using the lower, and mixed, precision operations.

\section*{Acknowledgment}
This work was supported by the funding for the Advanced Simulation and Computing program for Kokkos Kernels at Sandia National Laboratories.
Sandia National Laboratories is a multimission laboratory managed and operated by National Technology and Engineering Solutions of Sandia, LLC, a wholly owned subsidiary of Honeywell International, Inc., for the U.S. Department of Energy's National Nuclear Security Administration under contract DE-NA-0003525. This paper describes objective technical results and analysis. Any subjective views or opinions that might be expressed in the paper do not necessarily represent the views of the U.S. Department of Energy or the United States Government.

\bibliographystyle{plain}
\bibliography{ref}

\end{document}

%% file: codes/fixed-uniform.tex
\begin{algorithmic}[1]
  \Statex \hspace{-.5cm}FixedPoint($A_s$, $M_s$, $x_s^{(0)}$, $b_s$, $n_{Iters}$)
  \For {$i = 1, 2, \dots, n_{Iters}$}
    \State \emph{// Compute Residual}
    \State $r_s^{(i)} := b_s -  A_s x_s^{(i-1)}$    
    \State \emph{// Apply Preconditioner}
    \State $e_s^{(i)} := M_s^{-1} r_s^{(i)}$
     \State \emph{// Update Solution}
     \State $x_s^{(i)} := x_s^{(i-1)} + e_s^{(i)}$
  \EndFor
  \State return $x_s$
\end{algorithmic} 

%% file: codes/fixed-mixed.tex
\begin{algorithmic}[1]
  \Statex \hspace{-.5cm}MixedIterRef($A_{d}$, $M_{d}$, $b_{d}$, $n_{Iters}^{(inner)}$, $n_{Iters}^{(outer)}$)
  \State \emph{// Type-cast Matrix to single precision}
  \State $A_{s} := \mbox{single}(A_d)$
  \State $M_{s} := \mbox{single}(M_d)$
   \State \emph{// Initialize Solution and Residual} 
  \State $x_{d}^{(0)} := 0$
  \State $r_{d}^{(0)} := b_{d}\;\;\; (= b_d - A_d x_d^{(0)})$
  \State $\xi_d := \|r_{d}^{(0)}\|$
  \For {$k = 1, 2, \dots, n_{Iters}^{(outer)}$ iterations}
    \State \emph{// Compute Correction}
    \State $x_{s}:= 0$
    \State $r_{s} := \mbox{single}(r_d^{(k-1)}/\xi_d)$    
    \State $e_{s}^{(k)} := $ FixedPoint($A_{s}$, $M_{s}$, $x_{s}$, $r_{s}$, $n_{Iters}^{(inner)}$)
    \State \emph{// Update Solution}
    \State $e_{d}^{(k)} = \xi_d\cdot\mbox{double}(e_{s}^{(k)})$
    \State $x_{d}^{(k)} := x_{d}^{(k-1)} + e_{d}^{(k)}$
    \State \emph{// Update Residual}
    \State $r_{d}^{(k)} := b_{d} - A_{d} x_{d}^{(k)}$
    \State $\xi_d := \|r_{d}^{(k)}\|$
  \EndFor
\end{algorithmic} 

%% file: codes/mixed-trilinos.tex
\begin{algorithmic}[1]
  \Statex \hspace{-.5cm}Stratimikos Mixed-precision IR($A_{d}$, $M_{d}$, $b_{d}$, $n_{Iters}^{(inner)}$, $n_{Iters}^{(outer)}$)
  \State \emph{// Belos: Initialize iteration}
  \State $x_{d}^{(0)} := 0$
  \For {$k = 1, 2, \dots, n_{Iters}^{(outer)}$ iterations}
    \State \emph{// Belos: Compute residual}
    \State $r_{d}^{(k)} := b_{d} - A_{d} x_{d}^{(k-1)}$
    \State $r_{d}^{(k)} := r_d^{(k)}/\xi_d$ with $\xi_d := \|r_{d}^{(k)}\|$
    \State{// Belos: Apply preconditioner}
    \IndState {// Ifpack2: BTD solver in HalfPrecision}
    \DIndState $r_{s} := \mbox{single}(r_d^{(k)})$    
    \DIndState $x_{s}:= 0$
    \DIndState \emph{// Fixed-point iteration with BTDS preconditioner $M_s$}
    \DIndState \emph{// in single precision}    
    \DIndState $e_{s}^{(k)} := $ FixedPoint($A_{s}$, $M_{s}$, $x_{s}$, $r_{s}$, $n_{Iters}^{(inner)}$)
    \DIndState $e_{d}^{(k)} = \mbox{double}(e_{s}^{(k)})$
    \State \emph{// Update Solution}
    \State $x_{d}^{(k)} := x_{d}^{(k-1)} + \xi_d \cdot e_{d}^{(k)}$
  \EndFor
\end{algorithmic} 